\documentclass[reqno,11pt]{amsart}

\usepackage{mathdots}
\usepackage{tikz}
\usepackage{tikz-cd}
\usepackage{amssymb}
\usepackage{amsgen}
\usepackage{amsmath}
\usepackage{amsthm}
\usepackage{mathrsfs}
\usepackage{cite}
\usepackage{amsfonts}

\newcommand{\Bis}{\Gamma}
\newcommand{\skel}[1]{^{(#1)}}
\newcommand{\Is}{\mathop{\mathrm{Iso}}}
\newcommand{\dom}{\mathop{\boldsymbol d}}
\newcommand{\ran}{\mathop{\boldsymbol r}}

\newcommand{\supp}{\mathop{\mathrm{supp}}}

\newcommand{\inv}{^{-1}}

\newcommand{\til}[1]{\ensuremath{\widetilde {#1}}}

\usepackage{xcolor}

\newtheorem{Thm}{Theorem}[section]
\newtheorem{Prop}[Thm]{Proposition}

\newtheorem{Lemma}[Thm]{Lemma}
{\theoremstyle{definition}
}
{\theoremstyle{remark}
}
\newtheorem{Cor}[Thm]{Corollary}
{\theoremstyle{remark}
}
{\theoremstyle{remark}
}

{\theoremstyle{remark}
}
{\theoremstyle{remark}
}
{\theoremstyle{remark}
}
{\theoremstyle{remark}
\newtheorem*{Claim*}{Claim}}

\numberwithin{equation}{section}

\title{Crossed product rings of ample groupoids}

\author{Benjamin Steinberg}
\address[B.~Steinberg]{%
    Department of Mathematics\\
    City College of New York\\
    Convent Avenue at 138th Street\\
    New York, New York 10031\\
    USA}
\email{bsteinberg@ccny.cuny.edu}

\thanks{The author was supported by the NSF grant DMS-2452324, a Simons Foundation Collaboration Grant, award number 849561, and Marsden Fund Grant MFP-VUW2411.}
\date{\today}


\begin{document}
\begin{abstract}
We introduce a crossed product ring construction for ample groupoids, generalizing twisted groupoid algebras, skew groupoid rings and classical group crossed products.  Uniqueness theorems and simplicity theorems are proved for crossed product rings, with the strong\-est results established in the Hausdorff case.
\end{abstract}

\maketitle

\section{Introduction}
Given an action of a group $G$ on a commutative ring $R$ by automorphisms and a normalized $2$-cocycle $c\colon G\times G\to R^\times$, one can form the crossed product ring~\cite{Passman1989}.  In the case the action of $G$ on $R$ is trivial, the crossed product is a twisted group algebra.  If $R$ is a field and $G$ acts faithfully, then the crossed product ring is simple~\cite{Passman1989}.  The classical theory of central simple algebras says that every simple algebra that is finite dimensional over its center is Morita equivalent to a crossed product; see~\cite{Pierce1982}.

Twisted algebras of ample groupoids have been defined in~\cite{twists,twistedreconstruction} (see~\cite{DokuchaevExelPinedo2025} for the non-Hausdorff case).  They have received a lot of attention since then; see~\cite{BongcawelCabardoClark2026} for a uniqueness theorem and~\cite{Cortinas2025} for twisted Exel-Pardo algebras and simplicity of such algebras.

We consider here the more general notion of crossed systems where the groupoid acts by automorphisms on the ring $R$.   Like in the case of twists, this leads to considering an exact sequence $R^\times\times \mathscr G\skel 0\to \Sigma\to \mathscr G$, but this time the ``action'' of $\mathscr G$ on $R^\times\times \mathscr G\skel 0$ need no longer be trivial, i.e., the extension need not be ``central.''  For this reason, we need the action of $\mathscr G$ on $R$.    In the case that there is a continuous section $\mathscr G\to \Sigma$ sending units to units, the crossed product ring can be described in terms of a normalized $2$-cocycle.   Such a section exists whenever $\mathscr G$ is second countable Hausdorff.

Our main result is a uniqueness theorem for crossed products and a corresponding simplicity theorem.  The algebra of the unit space $\mathscr G\skel 0$ is naturally embedded in the crossed product ring as the diagonal subring.  It is shown that the centralizer  of the diagonal subring is ideal detecting, i.e., intersects nontrivially every nonzero ideal.  It is shown that if $\mathscr G$ is Hausdorff and the ring $R$ is an integral domain, then the diagonal subring is maximal commutative (i.e., self-centralizing) if and only if $\mathscr G_1$ is effective, where $\mathscr G_1$ is the subgroupoid of elements acting trivially on $R$.  Under these conditions, the diagonal subring is ideal detecting.  As a consequence, it is shown that if $R$ is a field and $\mathscr G$ is a minimal and effective Hausdorff groupoid, then any crossed product of $\mathscr G$ with $R$ is simple.  In fact, only $\mathscr G_1$ is needed to be effective.   Note that our uniqueness theorem, when restricted to twisted groupoid rings, implies the one from~\cite{BongcawelCabardoClark2026}.

In future work, we shall consider with additional authors crossed product rings coming from higher rank graphs equipped with cocycles.

The paper is organized as follows.  Section~2 introduces crossed systems for ample groupoids and proves their basic properties.  Then, in Section~3, the corresponding crossed product rings are introduced.  This generalizes both skew groupoid rings and twisted groupoid algebras.  The diagonal subring is also introduced.  Section~4 studies uniqueness theorems and simplicity.  The approach to uniqueness theorems via the centralizer of the diagonal subring is very much  inspired by~\cite{Nystedt}.  More precise results on the centralizer of the diagonal algebra and simplicity are obtained in the Hausdorff case.

\subsection*{AI Statement}
This paper was mostly written in 2023, but was put aside to work on other projects.  The mathematical content of this paper is entirely due to the author.  I used ChatGPT-6 Astra to proofread the paper and check correctness.  This found some very minor and easily correctable errors, which I fixed in my own fashion.  It also pointed out that my main result implies the uniqueness theorem of~\cite{BongcawelCabardoClark2026}.  I added a paragraph explaining this.  All text was written by me and I take full responsibility for the work in this paper.  

\section{Crossed systems}
A topological groupoid $\mathscr G$ is ample if its range map is a local homeomorphism and the unit space is locally compact, Hausdorff and totally disconnected.
Let $\mathscr G$ be a nonempty ample groupoid and $R$ a nonzero commutative ring with unit.  Write $\Bis(\mathscr G)$ for the inverse semigroup of compact open bisections of $\mathscr G$.

 A \emph{crossed system} for $\mathscr G$ over $R$ is a pair $(\theta,\mathcal E)$ where $\theta\colon \mathscr G\to \mathrm{Aut}(R)$, $\gamma\mapsto \theta_\gamma$,  is a locally constant (i.e., continuous) functor (also called a $1$-cocycle) and $\mathcal E$ is an exact sequence
\begin{equation}\label{eq:exact}
R^\times\times \mathscr G\skel 0\xrightarrow{\,\,i\,\,} \Sigma\xrightarrow{\,\,q\,\,} \mathscr G
\end{equation}
 of ample groupoids satisfying the compatibility condition with $\theta$.  Exactness means that $i,q$ are open and restrict to homeomorphisms of unit spaces, $i$ is injective, $q$ is surjective and $i(R^\times \times \mathscr G\skel 0) = q\inv(\mathscr G\skel 0)$.  The compatibility condition is that \[\sigma i(t,\dom(q(\sigma)))\sigma\inv = i(\theta_{q(\sigma)}(t),\ran(q(\sigma))),\] where we note that $q(\sigma i(t,\dom(q(\sigma)))\sigma\inv) =\ran(q(\sigma))$, and hence \[\sigma i(t,\dom(q(\sigma)))\sigma\inv=i(t',\ran(q(\sigma)))\] for a unique $t'\in R^\times$; our requirement is then that $t'=\theta_{q(\sigma)}(t)$.   In the case that $\theta$ is trivial, the crossed system is what is called a discrete $R$-twist in~\cite{twists,twistedreconstruction}.  
 
 We say that $\theta$ is \emph{faithful} if $\theta(\gamma)=\theta(\gamma')$ with $\dom(\gamma)=\dom(\gamma')$ and $\ran(\gamma)=\ran(\gamma')$ implies $\gamma=\gamma'$.  Notice that if $\theta$ is faithful, then $\mathscr G$ must be Hausdorff.  Indeed, if $\gamma_1,\gamma_2\in \mathscr G$ and either their ranges or domains are distinct, then using that $\mathscr G\skel 0$ is Hausdorff and $\ran,\dom$ are continuous, we can find disjoint neighborhoods of $\gamma_1,\gamma_2$.  If they have the same domain and range, then $\theta$ separates them.  Since $\theta$ is locally constant, we can then find disjoint neighborhoods of $\gamma_1,\gamma_2$.

If $q$ admits a continuous section  $s\colon \mathscr G\to \Sigma$ (not necessarily a functor) with $s(\mathscr G\skel 0)=\Sigma\skel 0$,  then we can define a normalized locally constant $2$-cocycle $c\colon \mathscr G\skel 2\to R^\times$ by the rule that  $i(c(\gamma,\gamma'), \ran(\gamma)) = s(\gamma)s(\gamma')s(\gamma\gamma')\inv$.  Normalized means that $c(x,x)=1$ for $x\in \mathscr G\skel 0$, and the $2$-cocycle condition means that for $(\alpha,\beta,\gamma)\in \mathscr G\skel 3$, we have \[\theta_{\alpha}(c(\beta,\gamma))c(\alpha,\beta\gamma) = c(\alpha\beta,\gamma)c(\alpha,\beta).\]   Conversely, given $\theta\colon \mathscr G\to \mathrm{Aut}(R)$ a continuous functor and a locally constant normalized $2$-cocycle $c$, we can define $\Sigma = R^\times\times \mathscr G$ (with the product topology with $R^\times$ discrete) and obtain $\mathcal E$ by  letting $i$ be the inclusion and $q$ the projection.  The domain and range on $\Sigma$ are defined as usual for the direct product but the multiplication for $(\alpha,\beta)\in \mathscr G\skel 2$ and $t,t'\in R^\times$ is given by \[(t,\alpha)(t',\beta) = (t\theta_{\alpha}(t')c(\alpha,\beta),\alpha\beta).\]  Associativity is easily checked from the $2$-cocycle condition and the continuity follows from the continuity of $\theta$ and $c$.  It is easily checked that $i$ and $q$ are open functors that are homeomorphisms of unit spaces (the case for $i$ uses that the $2$-cocycle is normalized).  Note that $s(\gamma) = (1,\gamma)$ is a continuous section of $q$.    There are examples of twists over Hausdorff ample groupoids~\cite{twistedreconstruction} that do not admit a continuous section and hence do not come from a locally constant $2$-cocycle. The correspondence between locally constant $2$-cocycles and isomorphisms of extensions with a continuous section is defined up to a continuous coboundary where $c$ is a \emph{$2$-coboundary} if there is a continuous mapping $f\colon \mathscr G\to R^\times$ with $f(\mathscr G\skel 0)=\{1\}$ and $c(\alpha,\beta) = f(\alpha)\theta_{\alpha}(f(\beta))f(\alpha\beta)\inv$.

The following is a variant of a result in~\cite{twistedreconstruction}.  Let us assume that $\theta$ and $\mathcal E$ are fixed.  We write $t\sigma$ for $i(t,\ran(q(\sigma)))\sigma$ and $\sigma t$ for $\sigma i(t,\dom(q(\sigma)))$.  Note that $\sigma t= \theta_{q(\sigma)}(t)\sigma$ by the compatibility condition with $\theta$.  Also these are free left/right actions of $R^\times$ on $\Sigma$ by homeomorphisms (no algebraic structure is preserved).

\begin{Prop}\label{p:loc.triv}
Let $U\in \Bis(\Sigma)$.  Then $q(U)\in \Bis(\mathscr G)$ and $\lambda\colon R^\times\times q(U)\to q\inv q(U)$ given by $\lambda(t,\gamma)=t(q|_U)\inv (\gamma)$ is a homeomorphism making the diagram
\[\begin{tikzcd}
R^\times \times q(U)\ar{rr}{\lambda}\ar{dr}[swap]{\pi_U} & & q\inv q(U)\ar{dl}{q}\\ &q(U) &
\end{tikzcd}\]
commute, and so $q$ is locally trivial.
\end{Prop}
\begin{proof}
That $q(U)$ is a compact open bisection and $q|_U\colon U\to q(U)$ is a homeomorphism follows from $U$ being a compact open bisection and using that $q$ is open and  a homeomorphism on unit spaces.
Since $i$, multiplication and $(q|_U)\inv$ are open and continuous, clearly $\lambda$ is open and continuous.  Injectivity follows since $t(q|_U)\inv (\gamma)=t'(q|_U)\inv (\gamma')$ implies $\gamma=\gamma'$ by applying $q$.  Therefore, $t(q|_U)\inv (\gamma)=t'(q|_U)\inv (\gamma)$, which implies that $t=t'$. For surjectivity, if $\sigma\in q\inv q(U)$, then we can find $\tau\in U$ with $q(\sigma)=q(\tau)$.  Then $\sigma\tau\inv = i(t,\ran(q(\sigma)))$, and so $\sigma = t\tau$.  Then $\lambda(t,q(\tau)) = t(q|_U)\inv (q(\tau)) = t\tau=\sigma$, as $\tau\in U$.  So $\lambda$ is surjective, completing the proof.
\end{proof}

Notice that since $R^\times$ is discrete, Proposition~\ref{p:loc.triv} implies that $q$ is a covering space.

A standard argument shows if $Y$ is second countable (or merely paracompact), locally compact, Hausdorff and totally disconnected, then any  surjective local homeomorphism $f\colon X\to Y$ has a global section, cf.~\cite{twistedreconstruction}.  In particular, $q$ will have a global section when $\mathscr G$ is second countable and Hausdorff.

If $f\in \mathrm{Aut}(R)$, we put $\mathscr G_f = \theta\inv(f)$; it is a clopen subspace and $\mathscr G_1$ is a clopen subgroupoid.  We call a compact open bisection $U$ \emph{homogeneous} if $U\subseteq \mathscr G_f$ for some $f\in \mathrm{Aut}(R)$.  The homogeneous compact open bisections form an inverse subsemigroup $\Bis_h(\mathscr G)$  of $\Bis(\mathscr G)$.  Similarly, we can talk about homogeneous bisections of $\Sigma$ with respect to the functor $\theta\circ q$. So $\Sigma_f =q\inv(\mathscr G_f)$, and $U\in \Bis(\Sigma)$ is homogeneous if $U\subseteq \Sigma_f$ for some $f$.  We write $\Bis_h(\Sigma)$ for the inverse semigroup of homogeneous compact open bisections of $\Sigma$.  We define, abusing notation, $\theta\colon \Bis_h(\Sigma)\setminus \{\emptyset\}\to \mathrm{Aut}(R)$ by $\theta_U = \theta_{q(\sigma)}$ for $\sigma\in U$.  This satisfies $\theta_U\theta_V = \theta_{UV}$ whenever $UV\neq \emptyset$.  We put $\theta_\emptyset=0$, the zero mapping on $R$.

\section{Crossed product rings}
Let $(\theta,\mathcal E)$ be a crossed system for $\mathscr G$ over $R$ and $U\in \Bis_h(\Sigma)$.  Define a mapping $\til 1_U\colon \Sigma\to R$ by
\[\til 1_U(\sigma) = \begin{cases}t, & \text{if}\ t\in R^\times, t\sigma\in U\\ 0, & \text{else.}\end{cases}\]   This is well defined since if $t\sigma,t'\sigma\in U$, then since $\dom(t\sigma) = \dom(t'\sigma)$ and $U$ is a bisection, we have that  $t\sigma=t'\sigma$, whence $t=t'$.  Also note that $\supp(\til 1_U) = q\inv q(U)$  (cf.~Proposition~\ref{p:loc.triv}). Here $\supp(f) = f\inv(R\setminus \{0\})$ for $f\colon \Sigma\to R$.

A function $f\colon \Sigma\to R$ is $R^\times$-\emph{contravariant} if $f(t\inv \sigma)=tf(\sigma)$ for all $t\in R^\times$. 

\begin{Prop}\label{p:indic.equiv}
The mapping $\til 1_U\colon \Sigma\to R$ is contravariant for $U\in \Bis_h(\Sigma)$.
\end{Prop}
\begin{proof}
Note that $s(t\inv \sigma)\in U$ if and only if $(st\inv)\sigma\in U$, and so either $t\til 1_U(\sigma)=0$ and $\til 1_U(t\inv \sigma)=0$, or both are nonzero and $\til 1_U(t\inv \sigma) = s = tst\inv = t\til 1_U(\sigma)$.
\end{proof}

We define $R\rtimes_{\theta,\mathcal E} \mathscr G$ as a left $R$-module to be the $R$-span in $R^\Sigma$ of the elements $\til 1_U$ with $U\in \Bis_h(\Sigma)$.  We will define an associative product on $R\rtimes_{\theta,\mathcal E}\mathscr G$ momentarily.  We first observe that if $\mathscr G$ is Hausdorff, then $R\rtimes_{\theta,\mathcal E}\mathscr G$ consists of precisely the locally constant contravariant mappings $f\colon \Sigma\to R$ with $q(\supp f)$ compact.
 This is similar to the case of twists in~\cite{twists,twistedreconstruction}.  Note that~\cite{DokuchaevExelPinedo2025} introduces algebras of twists over non-Hausdorff groupoids.

\begin{Prop}\label{p:locally.const.equiv}
Let $(\theta,\mathcal E)$ be a crossed system for $\mathscr G$ over $R$ with $\mathscr G$ Hausdorff.  Then $\Sigma$ is Hausdorff and $R\rtimes_{\theta,\mathcal E} \mathscr G$ consists of the locally constant, contravariant mappings $f\colon \Sigma\to R$ with $q(\supp(f))$ compact.
\end{Prop}
\begin{proof}
First note that $\Sigma$ is Hausdorff because it is a covering space of a Hausdorff space by Proposition~\ref{p:loc.triv}.
Let $A$ be the above-described set of locally constant mappings. Note that $\supp(f)$ is clopen for all $f\in A$. Observe that $q(\sigma)=q(\tau)$ if and only if $\tau\in R^\times \sigma$.  Hence if $f$ is contravariant, then $\supp(f)=q\inv q(\supp(f))$ and $\Sigma\setminus \supp(f) = q\inv q(\Sigma\setminus \supp(f))$.  Since $\supp(f)$ is clopen when $f$ is locally constant, we deduce that $q(\supp(f))$ is clopen for $f\in A$.  It now follows easily that $A$ is a submodule since $q(\supp(rf))\subseteq q(\supp(f))$ and $q(\supp(f+g))\subseteq q(\supp(f))\cup q(\supp(g))$.

First  we show that if $U\in \Bis_h(\Sigma)$, then $\til 1_U\in A$.  We already saw that $\til 1_U$ is contravariant in Proposition~\ref{p:indic.equiv}. Note that $q(\supp(\til 1_U)) = q(U)$, which is compact.  Secondly, since $\mathscr G$ is Hausdorff, $q(U)$ is compact open, and hence clopen.  Thus $\supp(\til 1_U) = q\inv q(U)$ is clopen.  Since $\til 1_U$ only takes nonzero values in $R^\times$,  it remains to show that, for each $t\in R^\times$, the set $\til 1_U\inv (t)$ is clopen.  But this set is $t\inv U$, which is clopen since $U$ is compact open, $\Sigma$ is Hausdorff and $R^\times$ acts on $\Sigma$ by homeomorphisms. It now follows that $R\rtimes_{\theta,\mathcal E} \mathscr G\subseteq A$.

For the converse, let $f\colon \Sigma\to R$ be locally constant and contravariant with $q(\supp(f))$ compact open.   We can cover $\supp(f)$ by homogeneous compact open bisections.  Since $q(\supp(f))$ is compact, we may find $U_1,\ldots, U_n\in \Bis_h(\Sigma)$ contained in $\supp(f)$ such that $q(U_1),\ldots, q(U_n)$ cover $q(\supp(f))$.  Moreover, since $\mathscr G$ is Hausdorff, we may assume that $q(U_1),\ldots, q(U_n)$ are pairwise disjoint by replacing them by the atoms in the finite boolean algebra generated by the compact open subsets $q(U_1),\ldots, q(U_n)$ of the compact open set $q(\supp(f))$ (and noting the union of the atoms is still $q(\supp(f))$, and that each atom of this Boolean algebra is contained in some $q(U_i)$ and hence is the image of some compact open bisection contained in $U_i$).  Since $U_1,\ldots, U_n$ are closed and compact open, we have that $f_i = f|_{U_i}$ is locally constant with compact support, for $i=1,\ldots, n$.  Then by the standard result for Steinberg algebras of Hausdorff groupoids~\cite{mygroupoidalgebra}, we can write $f_i = \sum_{j=1}^{m_i} r_{ij}1_{V_{ij}}$ where $V_{ij}\subseteq U_{i}$ are pairwise disjoint compact open bisections (necessarily homogeneous).  We claim that $f=\sum_{i=1}^n\sum_{j=1}^{m_i} r_{ij} \til 1_{V_{ij}}$.  Indeed, if $\sigma\in \supp(f)$, then there is a unique $i$ with $q(\sigma)\in q(U_i)$.  Then there is a unique $t\in R^\times$ with $t\sigma\in U_i$ and unique $1\leq j\leq m_i$ with  $t\sigma\in V_{ij}$.  Then $f(\sigma) =f(t\inv t\sigma) = tf(t\sigma) = tf_i(t\sigma) = tr_{ij} = r_{ij}\til 1_{V_{ij}}(\sigma)$.  Since $\til 1_{V_{kr}}(\sigma)=0$ if $k\neq i$ or $k=i$ but $r\neq j$, the desired claim follows.  This completes the proof.
\end{proof}

We will only occasionally need the description of $R\rtimes_{\theta,\mathcal E} \mathscr G$ given in Proposition~\ref{p:locally.const.equiv}.
To define the convolution product, consider a convolution product on contravariant functions $f\colon \Sigma\to R$ such that $|q(\supp(f))\cap \ran\inv(x)|<\infty$ for all $x\in \mathscr G\skel 0$.  It is straightforward to see that such mappings form an $R$-submodule $B$ of $R^\Sigma$.  Let $s\colon \mathscr G\to \Sigma$ be a set theoretic section.  For $f,g\in B$, define
\begin{equation}\label{eq:convolve}
f\ast_s g(\sigma) = \sum_{\ran(\gamma) = \ran(q(\sigma))}f(s(\gamma))\theta_{\gamma}(g(s(\gamma)\inv \sigma))
\end{equation}

\begin{Prop}\label{p:well.defined}
Retaining the previous notation, $(f,g)\mapsto f\ast_s g$ is a binary operation on $B$ satisfying the left and right distributive laws.  Moreover, if $s'\colon \mathscr G\to \Sigma$ is another set theoretic section, then $f\ast_{s'} g = f\ast_s g$.
\end{Prop}
\begin{proof}
First note that $f(s(\gamma))\neq 0$ implies that $\gamma\in q(\supp(f))$.  By assumption that $f\in B$ there are only finitely many choices of $\gamma\in q(\supp(f))$ with $\ran(\gamma) = \ran(q(\sigma))$.  Thus the sum in \eqref{eq:convolve} involves only finitely many nonzero terms.  If $t\in R^\times$, then since $q(t\inv \sigma)=q(\sigma)$, we have that
\[f\ast_s g(t\inv \sigma) = \sum_{\ran(\gamma) = \ran(q(\sigma))}f(s(\gamma))\theta_{\gamma}(g(s(\gamma)\inv t\inv\sigma)).\]
But then  \[\theta_{\gamma}(g(s(\gamma)\inv t\inv\sigma)) = \theta_{\gamma}(g(\theta_{\gamma\inv}(t)\inv s(\gamma)\inv \sigma)) = t\theta_{\gamma}(g(s(\gamma)\inv \sigma))\] since $g$ is contravariant.  Thus $f\ast_s g(t\inv \sigma) = tf\ast_s g(\sigma)$.
  Also, by construction, $q(\supp(f\ast_s g))\subseteq q(\supp(f))q(\supp(g))$, from which it easily follows that $f\ast_s g\in B$.  Clearly, $\ast_s$ satisfies the left and right distributive laws.

For the final statement, for each $\gamma\in \mathscr G$, there is $t_{\gamma}\in R^\times$ with $s'(\gamma)=t_{\gamma}s(\gamma)$, as $q(s'(\gamma)s(\gamma)\inv)=\ran(\gamma)$.  Therefore, if $\ran(\gamma)=\ran(q(\sigma))$, then
\begin{align*}
 f(s'(\gamma))\theta_{\gamma}(g(s'(\gamma)\inv \sigma))&= f(t_{\gamma}s(\gamma))\theta_{\gamma}(g(s(\gamma)\inv t_{\gamma}\inv\sigma))
\\  &= t_{\gamma}\inv f(s(\gamma))\theta_{\gamma}(g(\theta_{\gamma\inv}(t_{\gamma})\inv s(\gamma)\inv \sigma)) \\ &= t_{\gamma}\inv f(s(\gamma))t_{\gamma}\theta_{\gamma}(g(s(\gamma)\inv \sigma)) \\ &= f(s(\gamma))\theta_{\gamma}(g(s(\gamma)\inv \sigma)),
 \end{align*}
from which $f\ast_s g= f\ast_{s'} g$ follows.
\end{proof}

Since convolution is independent of the choice of section, we write $f\ast g$ from now on instead of $f\ast_s g$.

Now if $U\in \Bis_h(\Sigma)$, then $q(\supp(\til 1_{U})) = q(U)$ is a bisection and hence contains at most one element of $\ran\inv(x)$ for $x\in \mathscr G\skel 0$.  Thus $R\rtimes_{\theta,\mathcal E}\mathscr G$ is an $R$-submodule of $B$.

\begin{Prop}\label{p:is.an.algebra}
Let $(\theta,\mathcal E)$ be a crossed system for $\mathscr G$ over $R$.
\begin{enumerate}
\item If $U,V\in \Bis_h(\Sigma)$ and $r,r'\in R$, then $r\til 1_U\ast r'\til 1_V = r\theta_U(r')\til 1_{UV}$.
\item The  convolution product $(f,g)\mapsto f\ast g$ is an associative binary operation on $R\rtimes_{\theta,\mathcal E}\mathscr G$ and hence $R\rtimes_{\theta,\mathcal E}\mathscr G$ is a ring.
\item If $R^{\mathscr G} = \{r\in R\mid \theta_{\gamma}(r)=r, \forall \gamma\in \mathscr G\}$ is the fixed ring of $\mathscr G$, then $R\rtimes_{\theta,\mathcal E} \mathscr G$ is an $R^{\mathscr G}$-algebra under scalar multiplication.
\end{enumerate}
\end{Prop}
\begin{proof}
The first item is trivial when $U=\emptyset$.  Else,  choose a set theoretic section $s\colon \mathscr G\to \Sigma$ such that $s|_{q(U)}=(q|_U)\inv$.  Put $h= r\til 1_U\ast r'\til 1_V$ and $g= r\theta_U(r')\til 1_{UV}$.  Then $h(\sigma)=0$ unless there is $\gamma\in q(U)$ with $\ran(\gamma)=\ran(q(\sigma))$.  Such a $\gamma$ is then unique since $q(U)$ is a bisection and we must also have $\gamma\inv q(\sigma)\in q(V)$ in order for the product to be nonzero, that is, we need $q(\sigma)\in q(U)q(V)$ in order for $h(\sigma)\neq 0$.  But this is exactly the condition for $\til 1_{UV}(\sigma)$ to be nonzero.
Suppose now that $q(\sigma)\in q(U)q(V)$ and $\gamma\in q(U)$ is the unique element with $\ran(\gamma)=\ran(q(\sigma))$.  Then by choice of $s$, we have that $\til 1_U(s(\gamma))=1$ and so $h(\sigma) = r\theta_{\gamma}(r'\til 1_V(s(\gamma)\inv \sigma)) = r\theta_{\gamma}(r')\theta_{\gamma}(\til 1_V(s(\gamma)\inv \sigma))$.  First we note that $\theta_{\gamma} = \theta_U$.  Secondly, we are assuming $\gamma\inv q(\sigma)\in q(V)$, and so there is a unique $t\in R^\times$ with $ts(\gamma)\inv \sigma\in V$.  Then $\til 1_V(s(\gamma)\inv \sigma) = t$ and so $h(\sigma) = r\theta_U(r')\theta_{\gamma}(t)$.  On the other hand, $\theta_{\gamma}(t)\sigma = s(\gamma)ts(\gamma)\inv \sigma\in UV$ and so $\til 1_{UV}(\sigma) = \theta_{\gamma}(t)$.  Therefore, $g(\sigma) = r\theta_U(r')\theta_{\gamma}(t)$, and so $h=g$, as required.

It now is immediate that $R\rtimes_{\theta,\mathcal E} \mathscr G$ is closed under convolution.  To check associativity, it suffices to verify that if $r,s,t\in R$ and $U,V,W\in \Bis_h(\Sigma)$, then $(r\til 1_U\ast s\til 1_V)\ast t\til 1_W = r\til 1_U\ast (s\til 1_V\ast t\til 1_W)$.  But this is straightforward.  The left hand side is $r\theta_U(s)\theta_{UV}(t)\til 1_{UVW}$ and the right hand side is $r\theta_U(s\theta_V(t))\til 1_{UVW} = r\theta_U(s)\theta_{UV}(t)\til 1_{UVW}$ by (1) and since if $UV=\emptyset$, then $UVW=\emptyset$.

The final item is clear since if $c\in R^{\mathscr G}$, then for $r,s\in R$ and $U,V\in \Bis_h(\Sigma)\setminus \{\emptyset\}$, we have that  $r\til 1_U \ast cs\til 1_V =r\theta_U(cs)\til 1_{UV} = cr\theta_U(s)\til 1_{UV}=c(r\til 1_U\ast s\til 1_V)$ since $\theta_U(c)=c$.  This completes the proof.
\end{proof}

It follows from Proposition~\ref{p:locally.const.equiv} that if $\mathscr G$ is Hausdorff and the action $\theta$ is trivial (so that $\mathcal E$ is a discrete $R$-twist), then $R\rtimes_{\theta,\mathcal E}\mathscr G$ is the twisted Steinberg algebra considered in~\cite{twistedreconstruction}; see also~\cite{twists} where the dual convention to contravariance is used.
We call $R\rtimes_{\theta,\mathcal E} \mathscr G$ a \emph{crossed product ring} of $\mathscr G$ with $R$. In the case $\mathscr G$ is a group, these are well studied.  Note that $R\rtimes_{\theta,\mathcal E} \mathscr G$  is a left $R$-module and satisfies $r(f\ast g) =(rf)\ast g$ for all $r\in R$ and $f,g\in R\rtimes_{\theta,\mathcal E} \mathscr G$.


In the case the crossed system comes from a locally constant $2$-cocycle, the crossed product ring looks more like the familiar group crossed product ring.

\begin{Prop}\label{p:2-cocycle}
Suppose that the crossed system $(\theta,\mathcal E)$ comes from a locally constant $2$-cocycle $c$.  Let $A$ be the $R$-span of the $1_U$ with $U\in \Bis(\mathscr G)$.  Then we can define an associative multiplication on $A$ by
\begin{equation}\label{eq:twisted.mult}
f\ast g(\gamma) = \sum_{\gamma_1\gamma_2=\gamma}f(\gamma_1)\theta_{\gamma_1}(g(\gamma_2))c(\gamma_1,\gamma_2)
\end{equation}
 and $A\cong R\rtimes_{\theta,\mathcal E} \mathscr G$.  Moreover, if $\mathscr G$ is Hausdorff, then $A$ consists of the locally constant mappings $\mathscr G\to R$ with compact support.
\end{Prop}
\begin{proof}
Let $s\colon \mathscr G\to \Sigma$ be a continuous section with $s(\mathscr G\skel 0) = \Sigma\skel 0$ such that, for $(\gamma_1,\gamma_2)\in \mathscr G\skel 2$, we have $i(c(\gamma_1,\gamma_2),\ran(\gamma_1)) = s(\gamma_1)s(\gamma_2)s(\gamma_1\gamma_2)\inv$.  Note that $c(\gamma_1,\gamma_2)=1$ if either of $\gamma_1,\gamma_2\in \mathscr G\skel 0$ and that $s(\gamma_1)s(\gamma_2) = c(\gamma_1,\gamma_2)s(\gamma_1\gamma_2)$.  Since $s$ is a section of a local homeomorphism, it is an open map.

Define $\Phi$ from $R\rtimes_{\theta,\mathcal E} \mathscr G$ to the set of mappings from $\mathscr G$ to $R$ by $\Phi(f)(\gamma) = f(s(\gamma))$.  Clearly, $\Phi$ is $R$-linear.  Also note that if $U\in \Bis_h(\Sigma)$, then $q(U)\in \Bis(\mathscr G)$ and for each $\gamma\in q(U)$, there is $t_{\gamma}\in R^\times$ with $t_{\gamma}s(\gamma)\in U$.  Moreover, by continuity of $s$, $i$ and multiplication in $\Sigma$, we can find a compact open bisection $V_{\gamma}$ containing $\gamma$ such that $t_{\gamma}s(V_{\gamma})\subseteq U$.  By going to a finite subcover we may find $V_1,\ldots, V_n$ compact open bisections whose union is $q(U)$ and $t_1,\ldots, t_n\in R^\times$ with $t_is(V_i)\subseteq U$.  Moreover, since $q(U)$ is compact Hausdorff, being a compact open bisection and hence homeomorphic to a compact open subspace of the Hausdorff space $\mathscr G\skel 0$, we may assume that $V_1,\ldots, V_n$ are pairwise disjoint (by replacing them by the atoms in the finite Boolean algebra they generate).  Note that $\Phi(\til 1_U)(\gamma)=0$ unless $\gamma\in q(U)$, in which case  there is a unique $i$ with $\gamma\in V_i$, whence $t_is(\gamma)\in U$.  Therefore, $\Phi(\til 1_U)(\gamma) = t_i$ if $\gamma\in V_i$.  We conclude that $\Phi(\til 1_U) = \sum_{i=1}^n t_i1_{V_i}\in A$.

We also note that if $\Phi(f)=0$ and $\sigma\in \Sigma$, then $\sigma = ts(q(\sigma))$ for some $t\in R^\times$, and so $f(\sigma) = t\inv f(s(q(\sigma)))=t\inv \Phi(f)(q(\sigma))=0$.  Therefore, $f=0$.  Thus $\Phi$ is injective.  Since each $U\in \Bis(\mathscr G)$ is a finite disjoint union of homogeneous compact open bisections (the fibers of $\theta$ in $U$), it suffices to show that $1_U$ is in the image of $\Phi$ whenever $U\in \Bis_h(\mathscr G)$.  But then $s(U)$ is a compact open homogeneous bisection of $\Sigma$ and $\Phi(\til 1_{s(U)})(\gamma) = \til 1_{s(U)}(s(\gamma)) = 1_U(\gamma)$ since $q(\supp(\til 1_{s(U)})) = U$.  This completes the proof that $\Phi$ is an isomorphism of left $R$-modules.  It remains to show that $\Phi$ transports the product in $R\rtimes_{\theta,\mathcal E} \mathscr G$ to    \eqref{eq:twisted.mult}.  So let $f,g\in R\rtimes_{\theta,\mathcal E}\mathscr G$.

Note that if $\ran(\gamma_1)=\ran(\gamma)$ in $\mathscr G$ and $\gamma_2=\gamma_1\inv \gamma$, then $s(\gamma_1)s(\gamma_2)=c(\gamma_1,\gamma_2)s(\gamma)$, and so \[s(\gamma_2) = s(\gamma_1)\inv c(\gamma_1,\gamma_2)s(\gamma) = \theta_{\gamma_1\inv}(c(\gamma_1,\gamma_2))s(\gamma_1)\inv s(\gamma).\]  Therefore, $s(\gamma_1)\inv s(\gamma) = \theta_{\gamma_1\inv}(c(\gamma_1,\gamma_2))\inv s(\gamma_2)$.
Thus, using the section $s$ to compute the convolution in the crossed product, we have
\begin{align*}
\Phi(f\ast g)(\gamma) &= f\ast g(s(\gamma)) = \sum_{\ran(\gamma_1)=\ran(\gamma)}f(s(\gamma_1))\theta_{\gamma_1}(g(s(\gamma_1)\inv s(\gamma)))\\
&=  \sum_{\gamma_1\gamma_2=\gamma}\Phi(f)(\gamma_1)\theta_{\gamma_1}(g(\theta_{\gamma_1\inv}(c(\gamma_1,\gamma_2))\inv s(\gamma_2))) \\ &=
\sum_{\gamma_1\gamma_2=\gamma}\Phi(f)(\gamma_1)\theta_{\gamma_1}(\Phi(g)(\gamma_2))c(\gamma_1,\gamma_2),
\end{align*}
where we have made the  substitution $\gamma_2= \gamma_1\inv \gamma$ and used that $g$ is contravariant.  This completes the proof, as the final statement is standard, cf.~\cite{mygroupoidalgebra}.
\end{proof}

In the case where the $2$-cocycle $c$ is trivial, we write $R\rtimes_{\theta} \mathscr G$ and call it a \emph{skew groupoid ring}.  This is a special case of a groupoid algebra with coefficients in a sheaf considered in~\cite{Skewasconv}.  The sheaf of rings $\mathcal O$ is $p\colon R\times \mathscr G\skel 0\to \mathscr G\skel 0$ given by the projection and where the action is given by $\beta_{\gamma}(r,\dom(\gamma)) = (\theta_{\gamma}(r), \ran(\gamma))$.

If $\mathscr H$ is any open subgroupoid, then the crossed system $(\theta,\mathcal E)$ restricts to a crossed system $(\theta|_{\mathscr H}, \mathcal E|_{\mathscr H})$ where $\mathcal E|_{\mathscr H}$ is the exact sequence
\[R^\times\times \mathscr H\skel 0\xrightarrow{\,\,i\,\,} q\inv (\mathscr H)\xrightarrow{\,\,q\,\,} \mathscr H\] and it is straightforward from the definition that $q\inv(\mathscr H)$ is closed under the left and right actions of $R^\times$ on $\Sigma$. Moreover, extension by zero from $q\inv(\mathscr H)$ to $\Sigma$ embeds $R\rtimes_{\theta|_{\mathscr H}, \mathcal E|_{\mathscr H}}\mathscr H$ into $R\rtimes_{\theta,\mathcal E} \mathscr G$.  Indeed, $\Bis_h(q\inv(\mathscr H))\subseteq\Bis_h(\Sigma)$, and
for $U\in\Bis_h(q\inv(\mathscr H))$, the function $\til 1_U$
on $\Sigma$ is precisely the extension by zero of the corresponding
function on $q\inv(\mathscr H)$. 
Proposition~\ref{p:is.an.algebra} implies that this embedding preserves
multiplication. If $\mathscr G$ is Hausdorff, its image consists
precisely of those elements of $R\rtimes_{\theta,\mathcal E}\mathscr G$
supported on $q\inv(\mathscr H)$.

In particular, we may take $\mathscr H=\mathscr G\skel 0$.  In this case, we have $q\inv(\mathscr G\skel 0) = i(R^\times\times \mathscr G\skel 0)\cong R^\times\times \mathscr G\skel 0$ and there is a continuous section given by $(q|_{\Sigma\skel 0})\inv \colon \mathscr G\skel 0\to \Sigma\skel 0$.  Moreover, since the associated $2$-cocycle is normalized and $\theta|_{\mathscr G\skel 0}$ is trivial, we obtain the following from Proposition~\ref{p:2-cocycle}.

\begin{Prop}\label{p:diagonal.sub}
The subring $R\rtimes_{\theta|_{\mathscr G\skel 0},\mathcal E|_{\mathscr G\skel 0}}\mathscr G\skel 0$ of $R\rtimes_{\theta,\mathcal E} \mathscr G$ is a commutative algebra isomorphic to the ring $C_c(\mathscr G\skel 0,R)$ of locally constant mappings with compact support from $\mathscr G\skel 0$ to $R$.  The isomorphism takes $f\in R\rtimes_{\theta|_{\mathscr G\skel 0},\mathcal E|_{\mathscr G\skel 0}}\mathscr G\skel 0$  to $f\circ (q|_{\Sigma\skel 0})\inv\in C_c(\mathscr G\skel 0,R)$; the inverse map takes $1_U$, with $U\in \Bis(\mathscr G\skel 0)$, to $\til 1_{(q|_{\Sigma\skel 0})\inv(U)}$.    If $\mathscr G$ is Hausdorff, (whence $\mathscr G\skel 0$ is clopen), then $R\rtimes_{\theta|_{\mathscr G\skel 0},\mathcal E|_{\mathscr G\skel 0}}\mathscr G\skel 0$ consists precisely of those functions in $R\rtimes_{\theta,\mathcal E} \mathscr G$  supported on $q\inv(\mathscr G\skel 0)$.
\end{Prop}

If $\mathscr G$ is an ample groupoid a subset $X\subseteq \mathscr G\skel 0$ is \emph{invariant} if $\dom(\gamma)\in X$ implies $\ran(\gamma)\in X$. If $x\in \mathscr G\skel 0$, the \emph{orbit} of $x$ is $\mathcal O_x =\ran(\dom\inv(x))$, i.e., it consists of all $y\in \mathscr G\skel 0$ so that there is an arrow from $x$ to $y$.  It is the smallest invariant subset of $\mathscr G\skel 0$ containing $x$.    One says that $\mathscr G$ is \emph{minimal} if the only open invariant subsets of $\mathscr G\skel 0$ are $\emptyset$ and $\mathscr G\skel 0$; this is well known to be equivalent to every orbit of $\mathscr G$ being dense in $\mathscr G\skel 0$.   If $U$ is an open invariant subset of $\mathscr G\skel 0$, then $\mathscr G|_U$ is the open subgroupoid of $\mathscr G$ consisting of those elements $\gamma$ with $\dom(\gamma)\in U$ (whence $\ran(\gamma)\in U$).  Of course, $(\mathscr G|_U)\skel 0 = U$ by construction.  Given an exact sequence \eqref{eq:exact} and $U\subseteq \mathscr G\skel 0$ open invariant, we have that $\Sigma\skel 0\cap q\inv(U)$ is also invariant and $q\inv(\mathscr G|_U) = \Sigma|_{\Sigma\skel 0\cap q\inv(U)}$, as immediately checked from the definition.

\begin{Lemma}\label{l:open.inv.ideal}
Let $(\theta,\mathcal E)$ be a crossed system for $\mathscr G$ over $R$ and let $U\subseteq \mathscr G\skel 0$ be an open invariant subset.  Then $R\rtimes_{\theta|_{\mathscr G|_U},\mathcal E|_{\mathscr G|_U}} \mathscr G|_U$ is an ideal of $R\rtimes_{\theta,\mathcal E} \mathscr G$.  It is proper if $U$ is proper and nonzero if $\emptyset\neq U\subsetneq \mathscr G\skel 0$.
\end{Lemma}
\begin{proof}
The final statement is obvious since any element of $R\rtimes_{\theta|_{\mathscr G|_U},\mathcal E|_{\mathscr G|_U}} \mathscr G|_U$ is supported on $q\inv(\mathscr G|_U)$ and this ring is nonzero if $U\neq \emptyset$.  To check that $I=R\rtimes_{\theta|_{\mathscr G|_U},\mathcal E|_{\mathscr G|_U}} \mathscr G|_U$ is an ideal, it suffices to observe using Proposition~\ref{p:is.an.algebra} that if $V,W$ are homogeneous compact open bisections with $V\subseteq \Sigma|_{\Sigma\skel 0\cap q\inv(U)}$, then $VW,WV\subseteq \Sigma|_{\Sigma\skel 0\cap q\inv(U)}$.
\end{proof}

\section{Simplicity of crossed product rings}
In this section we discuss simplicity of crossed product rings.  In the lovely paper~\cite{Nystedt} (see also~\cite{Lundstrom2024corrigendum}) a very general result is proved about $S$-systems, which is a generalization of $S$-graded rings for a semigroup $S$.  A simplicity result is proved under a number of technical hypotheses and I believe that $R\rtimes_{\theta,\mathcal E} \mathscr G$ is a $\Bis_h(\Sigma)$-system meeting the necessary technical hypotheses, but I feel it is more useful to the reader to reprove the results in this concrete context rather than use the axiomatic approach because I think making all the relevant definitions and verifying the technical hypotheses would require nearly as much work.  Also in our setting we can explicitly describe the relevant centralizer algebras and hence make very concrete statements that generalize known results for Steinberg algebras~\cite{operatorsimple1,operatorguys2,groupoidbundles}.  Nonetheless, it is important to acknowledge the influence of~\cite{Nystedt}.  See also~\cite{simpleskew} for earlier work in this direction.

The key result will be to show that if $C_c(\mathscr G\skel 0,R)$ is a maximal commutative subring of $R\rtimes_{\theta,\mathcal E} \mathscr G$, $\mathscr G$ is minimal and $R$ has no proper nonzero $\mathscr G_x^x$-invariant ideals for some isotropy group $\mathscr G_x^x$, then $R\rtimes_{\theta,\mathcal E}\mathscr G$ is simple.  The maximal commutativity condition is known not to be necessary even in the special case of a twisted group algebra.  For example, as pointed out in~\cite{Oinert2009}, $\mathbb C$ is a twisted group ring of the two-element group $C_2=\{1,a\}$ over $\mathbb R$ where the $2$-cocycle $c$ satisfies $c(a,a)=-1$ (and all other values are $1$).  Clearly $\mathbb R$ is not a maximal commutative subring of $\mathbb C$, but $\mathbb C$ is simple.

We begin with a uniqueness theorem, which is called the ideal intersection property in~\cite{Nystedt}.  Our proof is essentially that of~\cite{Nystedt} without the axiomatics.  See~\cite{BongcawelCabardoClark2026} for a weaker uniqueness theorem for twisted groupoid algebras.

\begin{Thm}[Uniqueness theorem]\label{t:uniqueness}
Let $(\theta,\mathcal E)$ be a crossed system for $\mathscr G$ over $R$ and
let $A=R\rtimes_{\theta|_{\mathscr G\skel 0},\mathcal E|_{\mathscr G\skel 0}}\mathscr G\skel 0\cong C_c(\mathscr G\skel 0, R)$.  Let  $C(A)$ be the centralizer of $A$ in $R\rtimes_{\theta,\mathcal E}\mathscr G$.  Then $I\cap C(A)\neq 0$ for any nonzero ideal $I$ of $R\rtimes_{\theta,\mathcal E}\mathscr G$.
\end{Thm}
\begin{proof}
Put $B=R\rtimes_{\theta,\mathcal E}\mathscr G$.  In this proof we will write the convolution product as juxtaposition to ease notation.
Let $U\in \Bis_h(\Sigma)$ and $r\in R$.  Then $\til 1_{\ran(U)}\in A$ and $r\til 1_{\ran(U)}\til 1_U = r\til 1_{\ran(U)U} = r\til 1_U$.  Thus we see that $B$ is generated as a left $A$-module by the $\til 1_U$ with  $U\in \Bis_h(\Sigma)$.  Let $0\neq f=\sum_{i=1}^n a_i\til 1_{U_i}\in I$ with $a_i\in A$ and $U_i\in \Bis_h(\Sigma)$ with $n$ minimal.  Then the $U_i$ are distinct and all $a_i\neq 0$.   Let $\sigma\in \supp(f)$.  Then replacing $\sigma$ by a multiple $t\sigma$ with $t\in R^\times$, we may assume that $\sigma \in U_i$ for some $i$.  Relabelling, we may assume that $\sigma\in U_1$.   Choose a set theoretic section $s\colon \mathscr G\to \Sigma$ with $s(q(\sigma)) =\sigma$.  Then we have
\begin{equation}\label{eq:firstguyinA}
f \til 1_{U_1\inv}(\ran(\sigma)) = \sum_{\ran(\gamma) = q(\ran(\sigma))}f(s(\gamma))\theta_{\gamma}(\til 1_{U_1\inv}(s(\gamma)\inv \ran(\sigma)))
\end{equation}
But since $q(U_1\inv)$ is a bisection containing $q(\sigma)\inv$, if $\gamma\inv q(\ran(\sigma))\neq q(\sigma)\inv$, then $\til 1_{U_1\inv}(s(\gamma)\inv\ran(\sigma))=0$.  Thus $\gamma =q(\sigma)$ and so $s(\gamma) =s(q(\sigma))=\sigma$.  Therefore, \eqref{eq:firstguyinA} becomes \[f \til 1_{U_1\inv}(\ran(\sigma)) = f(\sigma)\theta_{q(\sigma)}(\til 1_{U_1\inv}(\sigma\inv))=f(\sigma)\neq 0\] as $\til 1_{U_1\inv}(\sigma\inv)=1$.  On the other hand, $f \til 1_{U_1\inv} = \sum_{i=1}^n a_i\til 1_{U_iU_1\inv}$ and $U_1U_1\inv\subseteq \Sigma\skel 0$.  Thus, resetting notation, we may assume without loss of generality that $U_1\subseteq \Sigma\skel 0$.

 Then $f= a+\sum_{i=2}^na_i\til 1_{U_i}$ with $a\in A$.  If $h=\sum_{i=2}^n a_i\til 1_{U_i}\in C(A)$, then $0\neq f\in C(A)$ and we are done. Else, since $A$ is spanned by the $r\til 1_V$ with $r\in R$ and $V\subseteq \Sigma\skel 0$ compact open (as a consequence of Proposition~\ref{p:diagonal.sub}), we can find such an $r$ and $V$ with $h r\til 1_V\neq r\til 1_V h$.    Then the commutator $[f,r\til 1_V]=f r\til 1_V-r\til 1_V f$ belongs to $I$.  But since $a$ commutes with $r\til 1_V$, we have
 $[f,r\til 1_V] = [a,r\til 1_V]+[h,r\til 1_V] =[h,r\til 1_V]\neq 0$.  But we have
 \begin{align*}
 [f,r\til 1_V]=[h,r\til 1_V] &= \sum_{i=2}^n (a_i\theta_{U_i}(r) \til 1_{U_iV}-r\til 1_V a_i\til 1_{U_i}) \\ &= \sum_{i=2}^n (a_i\theta_{U_i}(r) \til 1_{U_iVU_i\inv}-r\til 1_Va_i)\til 1_{U_i}
 \end{align*}
  as $U_iV = U_iVU_i^{-1}U_i$ since $V\subseteq \Sigma\skel 0$.    Since $a_i\theta_{U_i}(r)\til 1_{U_iVU_i\inv}-r\til 1_Va_i\in A$, for $i=2,\ldots, n$, we obtain a contradiction to the minimality of $n$.  We conclude that $0\neq f\in  C(A)\cap I$.
\end{proof}

In particular, if $C_c(\mathscr G\skel 0,R)$ is a maximal commutative subring of the crossed product, then it intersects nontrivially each nontrivial ideal of the crossed product.

\begin{Cor}\label{c:uniqueness.ck}
Let $(\theta,\mathcal E)$ be a crossed system for $\mathscr G$ over $R$.
Set $A=R\rtimes_{\theta|_{\mathscr G\skel 0},\mathcal E|_{\mathscr G\skel 0}}\mathscr G\skel 0\cong C_c(\mathscr G\skel 0, R)$ and suppose that $A$ is a maximal commutative subring of $R\rtimes_{\theta,\mathcal E}\mathscr G$.   Then $I\cap A\neq 0$ for any nonzero ideal $I$ of $R\rtimes_{\theta,\mathcal E}\mathscr G$.
\end{Cor}
\begin{proof}
This follows from Theorem~\ref{t:uniqueness} since $A$ is maximal commutative if and only if $C(A)=A$.
\end{proof}


The results of~\cite{Nystedt}, assuming they apply in our context, would say that simplicity is implied by $A=R\rtimes_{\theta|_{\mathscr G\skel 0},\mathcal E|_{\mathscr G\skel 0}}\mathscr G\skel 0\cong C_c(\mathscr G\skel 0, R)$ being maximal commutative and there being no proper nonzero ideal $I$ of $A$ with $\til 1_U\ast f\ast \til 1_{U\inv}\in I$ for all $f\in I$ and $U\in \Bis_h(\Sigma)$.  However, this seems to be a difficult condition to describe in terms of the data $\theta$ and $\mathcal E$.  Instead, we will try and give some necessary and some sufficient conditions for simplicity that are given in terms of this data.  Our results will be sharpest when $\mathscr G$ is Hausdorff, as is the case for classical ample groupoid algebras~\cite{operatorsimple1,groupoidprimitive,operatorguys2}.

If $G$ is a group acting by automorphisms on $R$, then $R$ is said to be \emph{$G$-simple} if the only $G$-invariant ideals of $R$ are $0$ and $R$.  Of course a field is $G$-simple independent of the action.  The notion of $G$-simplicity is important in the theory of simplicity of group crossed product rings.

Let $(\theta,\mathcal E)$ be a crossed system for $\mathscr G$ over $R$.  If $x\in \mathscr G\skel 0$, then the \emph{isotropy group} $\mathscr G^x_x$ at $x$ is the group of all $\gamma\in \mathscr G$ with $\dom(\gamma)=x=\ran(\gamma)$.  Note that $\theta$ restricts to an action of $\mathscr G^x_x$ on $R$ by automorphisms.

\begin{Lemma}\label{l:Gsimple.orbit}
Let $(\theta,\mathcal E)$ be a crossed system for $\mathscr G$ over $R$. Suppose that $R$ is $\mathscr G_x^x$-simple.  Then $R$ is $\mathscr G^y_y$-simple for all $y\in \mathcal O_x$.
\end{Lemma}
\begin{proof}
Let $\alpha\colon x\to y$ be an element of $\mathscr G$ and let $I$ be a nonzero $\mathscr G^y_y$-invariant ideal of $R$.  Then $\theta_{\alpha\inv}(I)$ is a nonzero ideal of $R$ and we claim that it is $\mathscr G^x_x$-invariant.  Indeed, if $\gamma\in \mathscr G^x_x$, then $\alpha \gamma\alpha\inv\in \mathscr G^y_y$, and so \[\theta_{\alpha}\theta_{\gamma}\theta_{\alpha\inv}(I) = \theta_{\alpha\gamma\alpha\inv} (I)=I.\]  But this means that  $\theta_{\gamma}\theta_{\alpha\inv}(I) = \theta_{\alpha\inv}(I)$.  Since $R$ is $\mathscr G^x_x$-simple, we conclude that $\theta_{\alpha\inv}(I)=R$ and hence $I=R$.  This completes the proof that $R$ is $\mathscr G^y_y$-simple.
\end{proof}

\begin{Thm}\label{t:simplicity}
Let $(\theta,\mathcal E)$ be a crossed system for $\mathscr G$ over $R$ and put $A=R\rtimes_{\theta|_{\mathscr G\skel 0},\mathcal E|_{\mathscr G\skel 0}}\mathscr G\skel 0\cong C_c(\mathscr G\skel 0, R)$.
\begin{enumerate}
\item If $R\rtimes_{\theta,\mathcal E} \mathscr G$ is simple, then  $\mathscr G$ is minimal.
\item Suppose that $A$ is a maximal commutative subring of $R\rtimes_{\theta,\mathcal E}\mathscr G$, $\mathscr G$ is minimal and  $R$ is $\mathscr G^x_x$-simple for some $x\in \mathscr G\skel 0$.  Then $R\rtimes_{\theta,\mathcal E}\mathscr G$ is simple.
\end{enumerate}
\end{Thm}
\begin{proof}
 If $\mathscr G$ is not minimal, then Lemma~\ref{l:open.inv.ideal} shows that $R\rtimes_{\theta,\mathcal E}\mathscr G$ has a nonzero proper ideal.  This proves (1).

For (2), let $I$ be a nonzero ideal of $R\rtimes_{\theta,\mathcal E}\mathscr G$.  Then $I\cap A\neq 0$ by Corollary~\ref{c:uniqueness.ck}.  Let $0\neq f\in I\cap A$.  Note that $f'=f\circ (q|_{\Sigma\skel 0})\inv\in C_c(\mathscr G\skel 0,R)$ by Proposition~\ref{p:diagonal.sub}, and hence we can write $f' = \sum_{i=1}^n r_i1_{U_i}$ where the $U_i\subseteq \mathscr G\skel 0$ are compact open and pairwise disjoint and the $r_i\neq 0$.  Then Proposition~\ref{p:diagonal.sub} tells us that $f=\sum_{i=1}^n r_i \til 1_{V_i}$ where $V_i= (q|_{\Sigma\skel 0})\inv (U_i)$.  It follows that $r_1\til 1_{V_1} = f\ast \til 1_{V_1}\in I$ with $r_1\neq 0$.  

Since $\mathscr G$ is minimal, $\mathcal O_x$ is dense in $\mathscr G\skel 0$.  Thus $U_1\cap \mathcal O_x\neq \emptyset$.  If $y\in U_1\cap \mathcal O_x$, then $R$ is $\mathscr G^y_y$-simple by Lemma~\ref{l:Gsimple.orbit}.  Thus, resetting notation, we may assume without loss of generality that $x\in U_1$, and hence $x'=(q|_{\Sigma\skel 0})\inv (x)\in V_1$.
 We claim that the set $J$ of $r\in R$ such that $r\til 1_V\in I$ for some compact open neighborhood $V$ of $x'$ in $\Sigma\skel 0$ is a nonzero $\mathscr G^x_x$-invariant ideal of $R$. Note that $0\neq r_1\in J$.   It is closed under addition since if $r\til 1_V,r'\til 1_{V'}\in I$ with $V,V'$ compact open neighborhoods of $x'$ in $\Sigma\skel 0$, then $r\til 1_{V\cap V'} = r\til 1_V\ast \til 1_{V'}\in I$ and similarly, $r'\til 1_{V\cap V'}\in I$.  Then $(r+r')\til 1_{V\cap V'}=r\til 1_{V\cap V'}+r'\til 1_{V\cap V'}\in I$ and so $r+r'\in J$.  If $r\in J$, $r\til 1_V\in I$ with $x'\in V$ and $r'\in R$, then $r'\til 1_V\ast r\til 1_V = r'r\til 1_V$, and so $rr'\in J$.  Thus $J$ is an ideal of $R$. We claim that $J$ is $\mathscr G_x^x$-invariant.  Let $\gamma\in \mathscr G^x_x$ and say that $\gamma=q(\sigma)$.  Note that $\sigma\in \Sigma^{x'}_{x'}$.    Then there is $U\in \Bis_h(\Sigma)$ with $\sigma\in U$.  Note that $\theta_U=\theta_{\gamma}$.  Let $r\in J$ and let $V\subseteq \Sigma\skel 0$ be a compact open neighborhood of $x'$ with $r\til 1_V\in I$. Then $\til 1_U\ast (r\til 1_V)\ast \til 1_{U\inv} = \theta_U(r)\til 1_{UVU\inv}=\theta_{\gamma}(r)\til 1_{UVU\inv}$.  But $x' = \sigma x'\sigma\inv\in UVU\inv$ and $UVU\inv \subseteq \Sigma\skel 0$, and so we conclude that $\theta_{\gamma}(r)\in J$.  Since $R$ is $\mathscr G^x_x$-simple, we deduce that $J=R$ and hence $\til 1_V\in I$ for some nonempty compact open subset $V\subseteq \Sigma\skel 0$ containing $x'$.

Next we observe that $\Sigma$ is minimal.  For if $U$ is a proper nonempty invariant open subset of $\Sigma\skel 0$, then $q(U)$ is a proper nonempty open subset of $\mathscr G\skel 0$ (since $q|_{\Sigma\skel 0}$ is a homoeomorphism) and it is invariant.  For if $\dom(\gamma)\in q(U)$, we can find $\sigma\in \Sigma$ with $q(\sigma)=\gamma$.  Then $q(\dom(\sigma))=\dom(\gamma)$ implies $\dom(\sigma)\in U$ (since $q|_{\Sigma\skel 0}$ is bijective) and hence $\ran(\sigma)\in U$.  Therefore, $\ran(\gamma) =q(\ran(\sigma))\in q(U)$.

 Consider $K=\{U\in \Bis_h(\Sigma)\mid \til 1_U\in I\}$.  Then since $\til 1_V\in I$ (from above), we have $V\in K$, and so $K\neq \{\emptyset\}$.  Also, note that $K$ is an ideal of the inverse semigroup $\Bis_h(\Sigma)$ since if $U\in K$ and $W\in \Bis_h(\Sigma)$, then $\til 1_W\ast \til 1_U= \til 1_{WU}\in I$, whence $WU\in K$, and similarly for $UW$.  Note that if $U,W\in \Bis(\Sigma\skel 0)$ with $W\in K$, then $U\cap W\in K$ as $\til 1_U\ast \til 1_W = \til 1_{UW} = \til 1_{U\cap W}$.  Also note that if $U,W\in K\cap \Bis(\Sigma\skel 0)$, then $U\cup W\in K$ since (say by Proposition~\ref{p:diagonal.sub}) \[\til 1_U+\til 1_W-\til 1_{U\cap W}= \til 1_{U\cup W}\] as we already observed that $U\cap W\in K$.

 Thus, if we can show that, for each $y\in \Sigma\skel 0$, there is a compact open neighborhood $W_y\in \Bis(\Sigma\skel 0)$ of $y$ with $W_y\in K$, then we will have $\Bis(\Sigma\skel 0)\subseteq K$.  Indeed, it will then follow that if $U\subseteq \Sigma\skel 0$ is compact open, we have $U=\bigcup_{y\in U}(U\cap W_y)$.  But $U\cap W_y\in K$ for each $y\in U$ by the previous paragraph, and so passing to a finite subcover (since $U$ is compact) we obtain $U$ is a finite union of such $U\cap W_y$.  Therefore, $U\in K$ by closure of $K$ under union.   So let $y\in \Sigma\skel 0$. Then since $\mathcal O_y$ is dense, there is an arrow $\sigma\colon y\to z$ with $z\in V$ (where we recall that $\emptyset\neq V\in K$).  Let $U\in \Bis_h(\Sigma)$ contain $\sigma$.  Then $\til 1_{U\inv VU}=\til 1_{U\inv}\ast (\til 1_V)\ast \til 1_U\in I$, whence $U\inv VU\in K\cap \Bis(\Sigma\skel 0)$, and $y=\sigma\inv z\sigma\in U\inv VU$.

 We now conclude that $K$ is an ideal of $\Bis_h(\Sigma)$ containing $\Bis(\Sigma\skel 0)$.  So if $U\in \Bis_h(\Sigma)$, then $U= UU\inv U\in K$, as $UU\inv \in \Bis(\Sigma\skel 0)$.  We conclude that $K=\Bis_h(\Sigma)$, and hence $\til 1_U\in I$ for all $U\in \Bis_h(\Sigma)$.  Hence, for $r\in R$, $r\til 1_U = (r\til 1_{UU\inv})\ast \til 1_U\in I$ and so $I=R\rtimes_{\theta,\mathcal E} \mathscr G$, as required.  This completes the proof.
\end{proof}

Since $\mathscr G^x_x$-simplicity is automatic when $R$ is a field, we obtain the following corollary.

\begin{Cor}\label{c:simplicity.field}
Let $(\theta,\mathcal E)$ be a crossed system for $\mathscr G$ over a field $K$ and put $A=K\rtimes_{\theta|_{\mathscr G\skel 0},\mathcal E|_{\mathscr G\skel 0}}\mathscr G\skel 0\cong C_c(\mathscr G\skel 0, K)$.
\begin{enumerate}
\item If $K\rtimes_{\theta,\mathcal E} \mathscr G$ is simple, then  $\mathscr G$ is minimal.
\item Suppose that $A$ is a maximal commutative subring of $K\rtimes_{\theta,\mathcal E}\mathscr G$ and $\mathscr G$ is minimal.  Then $K\rtimes_{\theta,\mathcal E}\mathscr G$ is simple.
\end{enumerate}
\end{Cor}

Note that it is not necessary for $A$ to be maximal commutative.

We next turn to describing the centralizer of $R\rtimes_{\theta|_{\mathscr G\skel 0},\mathcal E|_{\mathscr G\skel 0}}\mathscr G\skel 0$.  If $\mathscr G$ is an ample groupoid, then $\Is(\mathscr G) = \bigcup_{x\in \mathscr G\skel 0}\mathscr G^x_x$ is the \emph{isotropy} subgroupoid of $\mathscr G$.  It is not generally ample, but its interior $\mathrm{Int}(\Is(\mathscr G))$ is an open subgroupoid and hence ample.  The groupoid $\mathscr G$ is said to be \emph{effective} if $\mathrm{Int}(\Is(\mathscr G))=\mathscr G\skel 0$.

In what follows, $\mathscr G_1 = \theta\inv (1_R)$ and $\Sigma_1=q\inv (\mathscr G_1)$.  Note that these are both clopen subgroupoids, hence ample, and each compact open bisection of either groupoid is homogeneous.  The following result is inspired by~\cite{deCastroGoncalvesSteinberg2025}.

\begin{Prop}\label{p:centralizer.of.idems}
Let $(\theta,\mathcal E)$ be a crossed system for $\mathscr G$ over $R$. Let $A=R\rtimes_{\theta|_{\mathscr G\skel 0},\mathcal E|_{\mathscr G\skel 0}}\mathscr G\skel 0\cong C_c(\mathscr G\skel 0, R)$.
\begin{enumerate}
\item We have \[C(A)=\{f\in R\rtimes_{\theta,\mathcal E} \mathscr G\mid \supp(f)\subseteq \Is(\Sigma), f(\sigma)r=f(\sigma)\theta_{q(\sigma)}(r), \forall r\in R\}.\]
\item If $R$ is an integral domain, then $C(A) = \{f\in R\rtimes_{\theta,\mathcal E} \mathscr G\mid \supp(f)\subseteq \Is(\Sigma_1)\}$.
\item If $A$ is a maximal commutative subring of $R\rtimes_{\theta,\mathcal E}\mathscr G$, then $\mathscr G_1$ is effective.
\item If $\mathscr G$ is Hausdorff and $R$ is an integral domain, then $A$ is a maximal commutative subring of $R\rtimes_{\theta,\mathcal E}\mathscr G$ if and only if $\mathscr G_1$ is effective.
\end{enumerate}
\end{Prop}
\begin{proof}
Suppose that  $f(\sigma)\neq 0$.  If $\dom(\sigma)\neq \ran(\sigma)$, then we can find a compact open subset $W\subseteq \mathscr G\skel 0$ with $\dom(q(\sigma))\in W$ and $\ran(q(\sigma))\notin W$.  Let $U= (q|_{\Sigma\skel 0})\inv (W)$.  Choose a set theoretic section $s\colon \mathscr G\to \Sigma$ with $\sigma=s(q(\sigma))$.  Then  $f\ast \til 1_U(\sigma) = f(\sigma)\til 1_U(\sigma\inv \sigma) =f(\sigma)\neq 0$ since if $\ran(\gamma)=\ran(q(\sigma))$ and $\gamma\inv q(\sigma)\in q(U)=W$, then $\gamma = q(\sigma)$, and so $s(\gamma)=\sigma$.  But $\til 1_U\ast f(\sigma)=0$ because $q(\sigma)\notin Wq(\supp(f))=q(U)q(\supp(f))$ as $\ran(q(\sigma))\notin W$.  Therefore, we obtain $\til 1_U\ast f\neq f\ast \til 1_U$.  Since $\til 1_U\in A$, this shows that $f\notin C(A)$.  Hence for any $f\in C(A)$, we must have $\supp(f)\subseteq \Is(\Sigma)$.

Let $f\in R\rtimes_{\theta,\mathcal E}\mathscr G$ be supported on $\Is(\Sigma)$.  If $U\neq \emptyset$ is a compact open subset of $\Sigma\skel 0$ and $r\in R$, then for $\sigma\in \Is(\Sigma)$, we have that $f\ast r\til 1_U(\sigma) = 0=r\til 1_U\ast f(\sigma)$ unless $\dom(\sigma)=\ran(\sigma)\in U$.   On the other hand, if $\dom(\sigma)=\ran(\sigma)\in U$ and $\sigma\in \Is(\Sigma)$, choose a set theoretic section $s\colon \mathscr G\to \Sigma$ with $\sigma$ in the image and a section $s'$ with $s'(\mathscr G\skel 0)=\Sigma\skel 0$.  Then we have that
\begin{align*}
f\ast r\til 1_U(\sigma) = f(\sigma)\theta_{q(\sigma)}(r)\\
r\til 1_U\ast f(\sigma) = f(\sigma)r.
\end{align*}
Indeed, as before if $\ran(\gamma)=\ran(q(\sigma))$ with $\gamma\inv q(\sigma)\in q(U)$, then $\gamma=q(\sigma)$ and so $s(\gamma)=\sigma$.  From this $f\ast r\til 1_U(\sigma) = f(\sigma)\theta_{q(\sigma)}(r)$ follows.  The second equality follows since if $\ran(\gamma)=\ran(q(\sigma))$ and $\gamma\in q(U)$, then $\gamma=\ran(q(\sigma))$ and so $s'(\gamma) = \ran(\sigma)$, $s'(\gamma)\inv \sigma=\sigma$.    We conclude that $f$ commutes with every element $r\til 1_U$ where $r\in R$ and $U\subseteq \Sigma\skel 0$ is compact open if and only if $f(\sigma)\theta_{q(\sigma)}(r)=f(\sigma)r$ for every $r\in R$ and every $\sigma\in\supp(f)$.  Since the elements of the form $r\til 1_U$  with $U\in \Gamma(\Sigma\skel 0)$ span $A$ by Proposition~\ref{p:diagonal.sub}, we conclude that (1) holds.

For (2), note that if $f(\sigma)\neq 0$, then $f(\sigma)\theta_{q(\sigma)}(r) = f(\sigma)r$ for all $r\in R$ if and only if $\theta_{q(\sigma)}=1_R$, that is, $\sigma\in \Sigma_1$ since $R$ is a domain.

To prove (3), assume that $\mathscr G_1$ is not effective and let $\gamma\in \mathrm{Int}(\Is(\mathscr G_1))\setminus \mathscr G\skel 0$.  Let $U$ be a neighborhood of $\gamma$ contained in $\Is(\mathscr G_1)$.  Suppose that $\gamma=q(\sigma)$ and let $V$ be a compact open bisection containing $\sigma$ with $q(V)\subseteq U$.  Then $V\subseteq \Is(\Sigma_1)$ since $q|_{\Sigma\skel 0}$ is a homeomorphism and $\Sigma_1=q\inv(\mathscr G_1)$.  Moreover, $\sigma\notin q\inv(\mathscr G\skel 0)$. It follows that $\til 1_V\in C(A)\setminus A$ by (1).  Thus if $A$ is maximal commutative, then $\mathscr G_1$ is effective.

For the final item, we already know that it is necessary for $\mathscr G_1$ to be effective by (3).  For sufficiency, since $\mathscr G$ is Hausdorff, we have that $\Sigma$ is Hausdorff and hence $R\rtimes_{\theta,\mathcal E}\mathscr G$ consists of locally constant functions by Proposition~\ref{p:locally.const.equiv}. Suppose that $f\in C(A)$.  Then $\supp(f)\subseteq \Is(\Sigma_1)$ by (2). But since $f$ is locally constant, $\supp(f)\subseteq \mathrm{Int}(\Is(\Sigma_1))$.  But we claim $\mathrm{Int}(\Is(\Sigma_1))=q\inv(\mathscr G\skel 0)$.  Indeed, if $U$ is a compact open neighborhood contained in $\Is(\Sigma_1)$, then $q(U)$ is a compact open neighborhood contained in $\Is(\mathscr G_1)$, and so $q(U)\subseteq \mathscr G\skel 0$ since $\mathscr G_1$ is effective.  Thus $U\subseteq q\inv(\mathscr G\skel 0)$, and so $\mathrm{Int}(\Is(\Sigma_1))=q\inv(\mathscr G\skel 0)$.  Thus $f$ is a locally constant contravariant function on $q\inv(\mathscr G\skel 0)$ and so belongs to $A$.  Thus $A$ is a maximal commutative subring.
\end{proof}

Let us briefly explain how Proposition~\ref{p:centralizer.of.idems} recovers the uniqueness theorem of~\cite{BongcawelCabardoClark2026}.  Suppose that  $\theta$ is trivial and $\mathscr G$ is Hausdorff.  Let $\mathscr H$ be the interior of the isotropy subgroupoid of $\mathscr G$.  Proposition~\ref{p:centralizer.of.idems}(1) says $C(A)$ consists of the functions supported on $\Is(\Sigma)$. Since $\mathscr G$, and hence $\Sigma$, is Hausdorff, these functions are locally constant and hence have open support.  Thus $C(A)$ consists of the functions supported on  $q\inv(\mathscr H)=\mathrm{Int}(\Is(\Sigma))$, i.e., it is the twisted algebra of $\mathscr H$ with respect to the restricted twist.   Theorem~\ref{t:uniqueness} then says that this subalgebra has nonzero intersection with every nonzero ideal of the twisted groupoid algebra of $\mathscr G$.   This is the conclusion of the uniqueness theorem of~\cite{BongcawelCabardoClark2026} without the density hypothesis.

We may now deduce some sufficient criteria for simplicity in the case $\mathscr G$ is Hausdorff, which generalizes the known criterion for classical ample groupoid algebras~\cite{operatorsimple1,operatorguys2,groupoidprimitive}.

\begin{Cor}\label{c:simple}
Let $\mathscr G$ be a minimal Hausdorff groupoid.
Let $(\theta,\mathcal E)$ be a crossed system for $\mathscr G$ over an integral domain $R$.  If $\mathscr G_1$ is effective and $R$ is $\mathscr G_x^x$-simple for some unit $x\in \mathscr G\skel 0$, then $R\rtimes_{\theta,\mathcal E}\mathscr G$ is simple.   The latter condition automatically holds if $R$ is a field.
\end{Cor}

Clearly if $\mathscr G$ is effective, then $\mathscr G_1$ is effective.  Hence we obtain the following corollary.

\begin{Cor}
Let $\mathscr G$ be a minimal and effective Hausdorff groupoid and $K$ a field.  Then any crossed product $K\rtimes_{\theta,\mathcal E}\mathscr G$ is simple.  In particular, any twisted ample groupoid algebra of $\mathscr G$ over $K$ is simple.
\end{Cor}

On the other hand, if the action functor $\theta\colon \mathscr G\to \mathrm{Aut}(R)$ is faithful, then $\mathscr G_1$ is a principal groupoid (each isotropy group is trivial) and hence $\mathscr G_1$ is automatically effective.
 Hence we deduce the following corollary, which generalizes the classical fact from the theory of central simple algebras that if $G$ is a subgroup of $\mathrm{Aut}(K)$ with $K$ a field, then the crossed product $K\rtimes_{c} G$ with respect to any $2$-cocycle $c$ is simple.

\begin{Cor}\label{c:faithful.case}
Let $(\theta,\mathcal E)$ be a crossed system for a minimal groupoid $\mathscr G$ over a field $K$ and suppose that $\theta$ is faithful.  Then $K\rtimes_{\theta,\mathcal E}\mathscr G$ is simple.
\end{Cor}

\end{document}